\documentclass[11pt,a4paper]{article}
\usepackage[T1]{fontenc}
\usepackage{iftex}
\ifPDFTeX\usepackage[utf8]{inputenc}\fi
\usepackage{lmodern}
\usepackage[margin=27mm]{geometry}
\usepackage{amsmath,amssymb,amsthm,mathtools,microtype,enumitem}
\usepackage[hidelinks]{hyperref}
\hypersetup{pdftitle={Disjoint cycles of different lengths in digraphs of minimum outdegree three},pdfauthor={Duy Hieu Do},pdflang={en}}
\newtheorem{theorem}{Theorem}[section]
\newtheorem{lemma}[theorem]{Lemma}
\newtheorem{corollary}[theorem]{Corollary}
\newtheorem{proposition}[theorem]{Proposition}
\theoremstyle{remark}

\numberwithin{equation}{section}
\setlist[enumerate]{itemsep=3pt,topsep=4pt}
\title{Disjoint cycles of different lengths in digraphs  of minimum outdegree three}
\author{Duy Hieu Do\\
\small Institute of Mathematics, Vietnam Academy of Science and Technology,\\
\small Hanoi, Vietnam\\
\small\texttt{ddhieu@math.ac.vn}}
\date{}
\begin{document}
\maketitle
\begin{abstract}
We classify finite strong simple digraphs of minimum outdegree at least
three that admit positive vertex weights under which every two
vertex-disjoint directed cycles have equal weight. They are precisely
acyclic replacements of the seven-vertex Paley tournament, the
eight-vertex exception, and the cyclic digon family. Each replacement
has one entry, every nonsink has at least three internal outneighbors,
and every entry-to-sink path has the same weight across all replacements.
No indegree or cycle-factor assumption is required. For ordinary cycle
lengths, the replacements are layered with a common height $m$.
Their girths are exactly $2m$ or $3m$, and the smallest strong
ordinary-length exception without a cycle factor has sixteen vertices
and is unique.
The cycle-factor specialization confirms Tan's classification conjecture
and the Henning--Yeo conjecture for bipartite three-diregular digraphs,
with a weighted extension of the latter.
The proof combines the earlier regular classifications with a reduction
of maximum cycle packings to exceptional cores. Return signatures and
intersecting cycles of unequal lengths determine the attachments of
all uncovered vertices.
\end{abstract}

\section{Introduction}
Thomassen proved that minimum outdegree three forces two vertex-disjoint
cycles \cite{Thomassen1983}. Requiring different lengths is more
restrictive. Henning and Yeo conjectured that minimum outdegree four
suffices \cite{HenningYeo2012}, and Lichiardopol proved that conclusion
\cite{Lichiardopol2014}. At degree three, the problem instead calls
for a description of the exceptions.

Within the three-diregular class, Henning and Yeo also conjectured
that every bipartite digraph contains two vertex-disjoint cycles of
different lengths \cite{HenningYeo2012}. Tan proved this when a cycle
factor has at least two components \cite{Tan2015}. He constructed
the cyclic digon family in the same paper, classified the girth-three
exceptions \cite[Theorem~3]{Tan2017}, and settled girth four
\cite{Tan2020}. His conjecture in \cite{Tan2020} asserts that the
only three-diregular exceptions are the seven-vertex Paley tournament,
an eight-vertex digraph, and the cyclic digon family, defined below.
He, Cheng and Gao treated a factor with at least three components
\cite{HeChengGao2022}. The regular cases used here also include the
author's theorem for a factor with two components at girth at least
five \cite{Do2026TwoFactor} and the companion Hamiltonian-factor
classification \cite{HieuHamilton2026}.

For general digraphs of minimum outdegree three, Tan classified the
strong ordinary-length exceptions of girth two
\cite[Theorem~5]{Tan2023}. A cycle factor need not exist in a strong
exception. Tan's bipartite tournaments
$BT(n_1,n_2,n_3,n_4)$, $n_i\ge3$, provide such examples
\cite[Theorems~6--7]{Tan2021}. This digraph has four vertices
$r_1,\ldots,r_4$ and disjoint independent sets $Z_i$ of sizes $n_i$.
Its arcs are $r_i\to z$ for $z\in Z_i$ and $z\to r_j$ for
$z\in Z_i$, $j\ne i$; there are no other arcs.
Outgoing-layer replacements also appear
in \cite[Section~6]{AlbrechtsenSteiner2026}. We prove that every strong
exception, with arbitrary positive vertex weights, is an acyclic
replacement of one of the three types of exceptional cores.
No indegree, girth or cycle-factor assumption is imposed.

The central step is the weighted cycle-factor classification, derived
from the regular results above by suppression and path rigidity.
A maximum cycle packing then yields an exceptional endpoint core.
Return paths and intersecting cycles determine how the uncovered
vertices attach to this core. The non-strong case follows by adding
an acyclic prefix, extending the ordinary decomposition of
\cite[Theorem~4]{Tan2023} to positive weights.
Corollaries~\ref{cor:tan} and~\ref{cor:henning-yeo} derive Tan's
regular classification and the Henning--Yeo bipartite conclusion
from the cycle-factor theorem. The latter extends to arbitrary
positive vertex weights and to bipartite digraphs of minimum
outdegree at least three that possess a cycle factor.

All digraphs are finite, nonempty, simple and loopless; opposite arcs
are permitted. Cycles and paths are directed and simple, and a path
may be a singleton. A cycle's length is its number of vertices.
A digon is a cycle of length two. A cycle packing is a union of
vertex-disjoint cycles; it is a cycle factor if it spans the digraph. The
directed girth is the length of a shortest cycle. Three-diregular
means that every vertex has indegree and outdegree three.
A digraph is bipartite if its underlying undirected graph is bipartite.
We use $V(D),E(D)$ for vertex and arc sets, $D[S]$ for an induced
subdigraph and $D-S$ for deletion. Deleting a path or cycle deletes
its vertex set. The neighborhoods $N_D^+(v),N_D^-(v)$ have sizes
$d_D^+(v),d_D^-(v)$, with minima $\delta^+(D),\delta^-(D)$.
For $S\subseteq V(D)$, put
$N_D^\pm(S)=\bigcup_{v\in S}N_D^\pm(v)$.
The heads of a vertex are its outneighbors, and its outgoing row
is its set of outgoing arcs.
A strong component is cyclic if it contains a cycle. Strong components
are compared by reachability: a strict predecessor component is a
different component that can reach the given one, and strict successors
are defined dually. A terminal component has no arc to another component.
For $w:V(D)\to\mathbb R_{>0}$, put $w(S)=\sum_{v\in S}w(v)$.
For a subdigraph $H$, write $|H|=|V(H)|$ and $w(H)=w(V(H))$.
We call the following property \emph{NoU}:
\[
 w(C)=w(K)\qquad\text{for every two vertex-disjoint cycles $C,K$.}
\]
With unit weights this means that no disjoint cycle pair has different
ordinary lengths; we call this specialization ordinary NoU.

We describe the three exceptional types. The Paley tournament
$T_7$ has vertex set $\mathbb Z/7\mathbb Z$ and arcs
$i\to j$ when $j-i\in\{1,2,4\}$. For $n\ge2$, the digraph
$J_n=D_{2n}^{\,2}$ has pairs $\{u_i,v_i\}$ indexed by
$i\in\mathbb Z/n\mathbb Z$,
with a digon inside each pair and all four arcs from pair $i$ to
pair $i+1$. Finally, $X_8=D_8^3$ has vertices $0,\ldots,7$ and
arcs
\begin{equation}\label{ex:X8-definition}
 i\to i+1,i+2\pmod6,\quad
 i\to\begin{cases}7&i\text{ even},\\6&i\text{ odd},\end{cases}
 \quad6\to0,2,4,\quad7\to1,3,5,
 \qquad(0\le i<6).
\end{equation}
Write $\mathcal E=\{T_7,X_8\}\cup\{J_n:n\ge2\}$.
Membership in $\mathcal E$ is understood up to isomorphism.

Each member of $\mathcal E$ is strong and three-diregular.

An \emph{acyclic replacement} of $H\in\mathcal E$ is constructed as
follows. For each $i\in V(H)$ choose a disjoint finite acyclic digraph
$A_i$ with a distinguished entry $s_i$, from which every vertex is
reachable. Require every nonsink of $A_i$ to have at least three
outneighbors in $A_i$. For every sink $z$ of $A_i$, insert exactly
\[
 z\to s_j\qquad(j\in N_H^+(i)),
\]
and insert no other arcs between different $A_i$. A singleton
replacement is allowed. For positive vertex weights, the replacement
is \emph{balanced} if there is a common $L>0$ such that every
entry-to-sink path in every $A_i$ has total vertex weight $L$.

\begin{theorem}\label{thm:main}
Let $D$ be strong with $\delta^+(D)\ge3$, and let $w$ be a positive
vertex weighting. Then $(D,w)$ has NoU if and only if it is a balanced
acyclic replacement of a member of $\mathcal E$.
\end{theorem}

\begin{corollary}\label{cor:ordinary}
A strong digraph of minimum outdegree at least three has ordinary
NoU if and only if it is obtained from $H\in\mathcal E$ by the
following construction. Choose a common integer $m\ge1$. Each
replacement $A_i$ has levels $1,\ldots,m$, with its entry alone at
level one. All vertices are reachable from the entry. Internal arcs
go from one level to the next, and each vertex before the final
level has at least three heads in the next level. Each final-level
vertex has exactly the three external heads prescribed by $H$.
\end{corollary}

The internal arcs between successive levels are arbitrary subject
to these degree and reachability conditions.

Section~\ref{sec:complements} establishes the cycle-complement property
and the digon classification. Sections~\ref{sec:preparation}--\ref{ex:section}
develop the packing reduction and rigidity tools used to prove the
cycle-factor case in Section~\ref{class:section}.
Sections~\ref{sec:packing} and~\ref{sec:detours} describe the exceptional
packing cores and their attachments, leading to the proof of
Theorem~\ref{thm:main} in Section~\ref{sec:classification}.
Section~\ref{sec:consequences} gives the regular and bipartite
corollaries, factor and indegree specializations, girth restrictions,
minimum orders and the non-strong case.

\section{Cycle complements and digons}\label{sec:complements}

An arc is \emph{factor-allowed}, or simply \emph{allowed}, if it
belongs to a cycle factor. We first derive a restriction on cycle
complements from positive NoU and allowedness.

\begin{lemma}\label{comp:nested}
A digraph, possibly with loops, of minimum outdegree at least two
contains two directed cycles
whose vertex sets are properly nested. Consequently their weights differ
under every positive vertex weighting.
\end{lemma}
\begin{proof}
Take a longest directed path \(x_1\cdots x_m\). Every outneighbor of
\(x_m\) is on this path. Two distinct outneighbors \(x_i,x_j\), with
\(i<j\le m\), give the cycles \(x_i\cdots x_mx_i\) and
\(x_j\cdots x_mx_j\). The second vertex set is a proper subset of the
first. If $j=m$, the smaller cycle is a loop.
\end{proof}

\begin{lemma}\label{comp:phase}
Let $W$ be strong with positive vertex weights, and suppose every
cycle has weight $L>0$. There is a map
$\phi:V(W)\to\mathbb R/L\mathbb Z$ satisfying
$\phi(v)=\phi(u)+w(v)$ on every arc $uv$. On every cycle $K$,
the values $\phi(v)$, $v\in V(K)$, are pairwise distinct, as are
the values $\phi(v)-w(v)$, $v\in V(K)$.
Consequently every vertex has at most one inneighbor and at most
one outneighbor on $K$.
\end{lemma}
\begin{proof}
The traversal weight of a walk sums its arrival-vertex weights.
Every closed walk has weight in $L\mathbb Z$. Thus root-to-$v$
traversal weights modulo $L$ define $\phi(v)$: append the same
return walk to compare two choices. The arc identity follows.
Proper nonempty intervals of $K$ have weight strictly between zero
and $L$, so its $\phi$-values are distinct. Its adjusted values
$\phi(v)-w(v)$ are the phases of its cycle predecessors and are
also distinct. All $K$-predecessors of a fixed $v$ have phase
$\phi(v)-w(v)$; all $K$-heads of $u$ have adjusted phase $\phi(u)$.
Both sets therefore have size at most one.
\end{proof}

\begin{theorem}\label{comp:cc}
Let \(D\) be strong, with
\(\delta^+(D)\ge3\) and \(\delta^-(D)\ge2\). Suppose \(D\) has a positive
NoU vertex weighting and every arc is allowed. If \(C\) is a
directed cycle, every cyclic strong component of \(D-V(C)\)
induces exactly one directed cycle. Its weight is \(w(C)\).
\end{theorem}
\begin{proof}
Fix $C$, put $L=w(C)$, and let $W$ be a cyclic strong component
of $D-C$. Every cycle in $W$ has weight $L$; choose its phase
map $\phi$ from Lemma~\ref{comp:phase}.

We first prove an entry barrier: if $x\in W$ has one $W$-head
and $K$ is a cycle in $W-x$, every $C$-to-$x$ path with
interior outside $C$ meets $K$. At least two heads of $x$ are
outside $W$. There is a path $Q$ from $x$ to a vertex $z$ with
two distinct heads on $C$, whose other vertices lie in the union
$F$ of strict successor components of $W$ in $D-C$. If $x$
has two $C$-heads, take $Q=x$. Otherwise enter $F$ at a head
$f$ of $x$ and take a longest $f$-path there. Its last vertex
$z$ has at most one head in $F$: two would close unequal nested
cycles avoiding $C$. Successor-closure of $F$ then puts at least
two heads of $z$ on $C$. Any $C$-to-$x$ path $P$ with interior
outside $C$ avoids $F$, since $F$ cannot return to $W$ there.
If $P$ avoided $K$, close the simple concatenation $PQ$ through
the two heads of $z$ and their return intervals on $C$. The two
cycles have properly nested vertex sets and both avoid $K$,
contradicting positive NoU. This proves the barrier.

Continue with such an $x$, supposing $W-x$ cyclic. For its cycles
$K$ define
\[
 T_K=\{u\in W-V(K):u\text{ reaches }x\text{ in }W-V(K)\}.
\]
Every full-graph predecessor of $T_K$ lies in $T_K\cup V(K)$.
This is immediate within $W$. An outside predecessor $u$ is
reachable from $C$ by a path with interior outside $C$ (trivial if
$u\in C$); this path
avoids $W$, since otherwise its suffix and the arc into $T_K$
would put $u$ in $W$. Appending that arc and a path to $x$
violates the entry barrier. The phase lemma and $\delta^-(D)\ge2$
therefore give
\begin{equation}\label{eq:complements:10}
 N_D^-(T_K)\subseteq T_K\cup V(K),\qquad
 \delta^-(D[T_K])\ge1.
\end{equation}
A vertex with one $T_K$-predecessor has exactly one further
predecessor, on $K$.

Choose $K$ minimizing $|T_K|$ and put $T=T_K$. If $T-x$ had
a cycle $J$, every $K$-vertex would be reachable from $C$ avoiding
$T$: a $C$-to-$x$ path first enters $T$ from $K$, by
\eqref{eq:complements:10}; keep its prefix and then follow $K$.
If a $K$-vertex belonged to $T_J$, the path just constructed
followed by its witnessing path to $x$ would give a $C$-to-$x$
walk avoiding $J$. Deleting repetitions would violate the entry
barrier for $J$. Thus $K\cap T_J=\varnothing$.
Every vertex on a witnessing path for $T_J$ also lies in $T_J$,
so that path avoids $K$, giving $T_J\subseteq T\setminus V(J)$.
This contradicts minimality. Thus $T-x$ is acyclic. Every vertex
of $T$ reaches $x$. For each $u\in T$, following predecessors
inside $T$ eventually finds a cycle with a directed path to $u$.
That cycle contains $x$, so $x$ also reaches $u$. Hence $T$ is strong, and
the unique $W$-head of $x$ lies in $T$.

For $u\ne x$, all $x$-to-$u$ paths in $T$ have the same traversal
weight $d(u)$: append a fixed return to $x$; an additional overlap
would create a cycle in $T-x$, so the concatenation is a simple
cycle of weight $L$. Put $d(x)=0$. Appending an arc $uv$ with
$v\ne x$ to an $x$-to-$u$ path cannot revisit $v$, since that
would create a cycle in $T-x$. Thus $d(v)=d(u)+w(v)$.
If $T$ is not a cycle, follow the forced outgoing chain from $x$
to its first branching vertex $y$. Vertices before $y$ have
smaller traversal weight, while every vertex outside the forced
prefix ending at $y$ is reached after $y$ and has larger weight. Thus $y$ is unique at distance $d(y)$.
There is no arc $y\to x$. If it existed, take another $T$-head of
$y$ and a simple return path to $x$ in $T$. This return cannot
meet the forced chain before $x$: such a meeting would create a
cycle in $T-x$. Thus the new cycle contains the whole forced
chain and at least one additional vertex. Its positive weight is
larger than that of the direct closure through $y\to x$, whereas
both must have weight $L$.
Choose two heads $a,b\ne x$ of $y$. Every $T$-predecessor of
either has traversal weight $d(y)$ and hence is $y$. Their further
$K$-predecessors both have phase $\phi(y)$, so they coincide at
some $k\in K$. Consequently
\begin{equation}\label{eq:complements:12}
 N_D^-(a)=N_D^-(b)=\{y,k\}.
\end{equation}
Every cycle factor must use the two rows $y,k$ to supply the
incoming arcs at $a,b$. Thus row $y$ must choose one of these
two heads, and its third outgoing arc is in no factor, contrary
to allowedness.

It follows that $T$ is a cycle. All its outside predecessors lie
on $K$, and each $K$-vertex has at most one head on $T$ by the
phase lemma. Hence $D-T$ has minimum outdegree at least two; its nested
cycles from Lemma~\ref{comp:nested} have different positive weights
and both avoid $T$, another contradiction. We have proved that
every internal-outdegree-one vertex of $W$ belongs to every
$W$-cycle.

The last vertex of a longest path in $W$ has internal outdegree
one, since two heads would close unequal nested cycles. Thus the
intersection $M$ of all $W$-cycle vertex sets is nonempty, and
$W-M$ is acyclic. If nonempty, it has a sink $u$ whose $W$-heads
all lie in $M$, hence on any fixed $W$-cycle. The phase lemma
gives exactly one such head, forcing $u\in M$, a contradiction.
Thus $W=M$: every cycle spans $W$, and an additional internal arc
would close a proper-subset cycle. Therefore $D[W]$ is precisely
one cycle, of weight $L$.
\end{proof}

We say that \(D\) has the \emph{cycle-complement property} (CC) if, after
deletion of any directed cycle, every cyclic strong component induces
exactly one directed cycle.

\begin{lemma}\label{comp:factor-strong}
A nonempty digraph with CC, minimum outdegree at least two and a cycle factor
is strong.
\end{lemma}
\begin{proof}
If $S$ were a proper terminal strong component, its internal minimum
outdegree would be at least two. A factor cycle $C$ outside $S$
exists, since a cycle cannot cross strong components. In $D-C$,
$S$ remains a cyclic strong component, so CC makes it an induced
simple cycle. Terminality would then give its vertices outdegree
one, a contradiction.
\end{proof}

\begin{lemma}\label{comp:strong-two}
If \(D\) is strong, \(\delta^+(D)\ge3\), \(\delta^-(D)\ge2\), and \(D\)
has a positive NoU vertex weighting, then \(D-x\) is strong
for every vertex \(x\).
\end{lemma}
\begin{proof}
The graph \(D-x\) has minimum outdegree at least two and minimum
indegree at least one. If it is not strong, its condensation has a
source component \(S\) and a distinct terminal component \(T\).
Every vertex of \(S\) has an internal predecessor, so \(S\) contains
a cycle. Every vertex of \(T\) has at least two internal heads, so
Lemma~\ref{comp:nested} supplies two nested cycles of different
positive weights in \(T\). Both avoid the cycle in \(S\), a
contradiction.
\end{proof}

\begin{theorem}[Digon structure]\label{comp:digon}
Let $D$ be strong, with $\delta^+(D)\ge3$, $\delta^-(D)\ge2$,
a positive NoU weighting and CC. If $D$ contains a digon, then
$D\cong J_n$ for some $n\ge2$.
\end{theorem}
\begin{proof}
Fix a digon \(C=\{s,t\}\). Every terminal strong component \(Z\) of
\(D-\{s,t\}\) contains a cycle, since its internal minimum outdegree
is at least one. The cycle-complement property makes \(D[Z]\) exactly
one cycle; write $\operatorname{succ}_Z$ for its successor map.
Terminality and \(\delta^+(D)\ge3\) then force every
\(z\in Z\) to have exactly the heads
\begin{equation}
 \{\operatorname{succ}_Z(z),s,t\}.                  
 \label{eq:complements:13}
\end{equation}
Both $\{s,t\}$ and $Z$ have at least two vertices.
After deletion of any one vertex, each set still has a vertex and
the remaining digraph is strong by Lemma~\ref{comp:strong-two}.
Thus no set of at most one vertex separates these two sets.
Menger's theorem gives disjoint paths from $s,t$ to distinct
$a,b\in Z$, stopped at their first $Z$-vertices. Their interiors
avoid \(C\cup Z\). Close them by \(a\to s\) and \(b\to t\), obtaining
disjoint cycles \(E_s,E_t\). If \(\operatorname{succ}_Z(a)\ne b\),
insert that successor between \(a\) and \(s\) in \(E_s\). The enlarged
simple cycle still avoids \(E_t\), contradicting positivity and NoU. Thus \(\operatorname{succ}_Z(a)=b\).
Symmetrically \(\operatorname{succ}_Z(b)=a\), so \(Z=\{a,b\}\) is a
digon, and each of its vertices has arcs to both \(s,t\).

Form an auxiliary digraph whose vertices are all unordered digon
pairs in \(D\), with \(A\to B\) when the pairs are disjoint and every
vertex of \(A\) has exactly its mate and the two \(B\)-vertices as
heads. The preceding argument gives every vertex of this finite
nonempty digraph an incoming arc. It therefore has a directed cycle
\(A_0,\ldots,A_{h-1},A_0\), with distinct nodes and \(h\ge2\).

We check possible overlaps of its pairs. Write
\(N[z]=\{z\}\cup N_D^+(z)\). For a pair \(A=\{a,b\}\) on this
auxiliary cycle, with next pair \(B\),
\begin{equation}
 N[a]=N[b]=A\cup B.                                
 \label{eq:complements:14}
\end{equation}
If another pair on the cycle is \(\{a,c\}\), with \(c\notin A\),
then \(N[c]=N[a]\), so \(c\in B\). Write \(B=\{c,d\}\), and let
\(B'\) be its next pair. Equation \eqref{eq:complements:14} gives
\(B\cup B'=A\cup B\); since \(B'\) is disjoint from \(B\), it follows
that \(B'=A\). Thus all arcs between $A$ and $B$ occur in both
directions, and their four-vertex union has no outgoing arc.
Strongness makes it all of
\(D\), giving $D\cong J_2$.

If there is no partial overlap, all pairs on the auxiliary cycle are
vertex-disjoint. Their union has no outgoing arc and is nonempty,
so strongness again makes it all of \(D\). The prescribed outgoing
heads give exactly $J_h$, proving the classification.
\end{proof}
\section{Preparing a maximum cycle packing}\label{sec:preparation}

For a cycle packing $F$, put $B=V(F)$ and $U=V(D)\setminus B$.
Let $f$ follow $F$ on $B$ and fix $U$; its fixed points are
bookkeeping devices, not arcs of $D$. Define the shifted residual by
\begin{equation}\label{red:residual-definition}
 u\to v\in E(R_F)\quad\Longleftrightarrow\quad
 u\to f(v)\in E(D)\setminus E(F).
\end{equation}

\begin{lemma}[Maximum-packing preparation]\label{red:prepared-reduction}
Let $D$ have minimum outdegree at least three and positive NoU weights.
Let $F$ be a cycle packing covering as many vertices as possible, with
$r\ge1$ components. No cycle of $R_F$ meets $U$. Every terminal strong
component $T$ of $R_F$ is contained in $B$ and meets every component
of $F$. There are nonempty directed $F$-paths $(P_t)_{t\in T}$,
each ending at $t$, partitioning $B$, and a simple loopless endpoint
digraph $K$ on $T$ such that:
\begin{enumerate}
\item $K$ has a factor $F_K$ with $r$ components, and
      $R_{F_K}\cong R_F[T]$ is strong;
\item $d_K^+(t)=d_D^+(t)$ for every $t\in T$, and
      $\delta^-(K)\ge2$;
\item with weights $W_t=w(P_t)$, $K$ has positive NoU, is strong,
      has every arc factor-allowed, and has CC.
\end{enumerate}
Every outgoing head of an endpoint lies in $B$. Every cycle and factor
of $K$ lifts through its full paths, preserving disjointness and the
number of factor components.
\end{lemma}
\begin{proof}
Covered rows lose one arc in the residual and uncovered rows lose none,
so $\delta^+(R_F)\ge2$. The residual is simple and loopless: a loop
at a covered vertex would be its deleted factor arc, and a loop at an
uncovered vertex would be a loop of $D$.

If a residual cycle $Q$ met $U$, let $\sigma$ follow $Q$ and fix all
other vertices. The permutation $f\circ\sigma$ uses actual nonfactor
arcs of $D$ on $Q$, keeps the old factor arcs off $Q$, and retains
only the artificial fixed points at $U\setminus V(Q)$. No changed row
can become fixed, as that would require a loop of $D$. Removing the
remaining artificial fixed points gives actual disjoint cycles
covering $B$ and at least one new vertex of $U$, a contradiction.
In particular, $D[U]=R_F[U]$ is acyclic.

Terminality gives $\delta^+(R_F[T])\ge2$, so every vertex of $T$ lies
on a residual cycle. Thus $T\subseteq B$ and $|T|\ge3$. Initially
let $B_0$ be the union of the $F$-cycles meeting $T$. For $t\in T$,
let $t^-$ be the preceding $T$-vertex on its own $F$-cycle, possibly
$t$ itself. Let $P_t$ follow $F$ from $\alpha_t=f(t^-)$ to $t$.
These paths partition $B_0$, and their starts run through $f(T)$.
On $T$ define $K^*$ by $t\to s$ when $t\to\alpha_s$ is an actual arc.
Terminality retains every outgoing head of $t$: its factor head is
$f(t)$, and each other head is $f(v)$ with $v\in T$. In particular,
all endpoint heads lie in $B$. Distinct starts preserve row degrees
and prevent parallel arcs.

Temporarily loops are allowed. Each core cycle lifts through whole
paths to an actual simple cycle; a loop closes a nonsingleton path,
since a singleton loop would be an original loop. Thus $K^*$ inherits
NoU with positive weights $W_t$. Lemma~\ref{comp:nested} gives two
unequal nested cycles, also when a loop is present. If $B_0\ne B$,
an omitted $F$-cycle avoids both lifts, contradicting NoU. Hence
$B_0=B$. A loop at $t$ is also impossible: deleting $t$ leaves minimum
outdegree at least two and gives unequal nested cycles disjoint from
that loop. Set $K=K^*$.

Let $g(t)$ be the next $T$-vertex on the same packing cycle. The arcs
$t\to g(t)$ form $F_K$ with exactly $r$ components; a fixed point
would be a loop of $K^*$, already excluded. Since
$\alpha_{g(t)}=f(t)$, equation~\eqref{red:residual-definition} gives
$R_{F_K}=R_F[T]$ under the endpoint labels. In particular,
\[
 d_K^-(g(t))=1+d_{R_F[T]}^-(t)\ge2.
\]
Every residual arc lies on a residual cycle. Following that cycle
and fixing the other vertices gives a permutation $\sigma$ for which
$g\circ\sigma$ defines a cycle factor of $K$. Its selected rows use
actual arcs $u\to g(\sigma(u))$ and the other rows keep their factor
arcs. This factor contains the chosen nonfactor arc. The factor arcs
already belong to $F_K$, so every arc of $K$ is factor-allowed.

If $S$ is a terminal strong component of $K$, then $g(S)\subseteq S$;
the permutation property gives $g(S)=S=g^{-1}(S)$. A residual arc
$u\to v$ with $u\in S$ corresponds to the actual arc $u\to g(v)$,
so $g(v)\in S$ and then $v\in S$. Thus $S$ is closed under residual
arcs. Strongness of $R_{F_K}$ forces $S=V(K)$, so $K$ is strong.
Theorem~\ref{comp:cc} supplies CC. The full-path lifts give the
remaining assertions.
\end{proof}

A spanning cycle factor is automatically maximum by covered vertices.
In that special case $B=V(D)$ and the preparation paths cover all
original vertices. This is the specialization used in the next
cycle-factor reductions.

\section{Path rigidity and suppression}
\label{sec:tools}

\begin{lemma}[Spanning paths and paired cycles]\label{red:paired-rigidity}
Let $H$ be a finite simple loopless digraph with at least two vertices.
Suppose:
\begin{enumerate}[label=(\roman*)]
\item every positive vertex weighting of $H$ satisfying the equal-weight
equations for vertex-disjoint cycles of equal ordinary length is constant;
\item every two distinct vertices lie together on a cycle $C$ with a
vertex-disjoint cycle $K$ of the same ordinary length.
\end{enumerate}
Let a positively weighted NoU digraph $D$ have a partition into nonempty
directed paths $(P_i)_{i\in V(H)}$, with first and last vertices $s_i,t_i$.
Suppose $t_i\to s_j$ is an actual arc whenever $i\to j\in E(H)$.
Then all path weights are equal, every nonterminal path vertex has just
its immediate path successor as a head, and
\[
 N_D^+(t_i)=\{s_j:i\to j\in E(H)\}.
\]
In particular, if $\delta^+(D)\ge2$, all paths are singletons,
$D\cong H$, and its weights are constant.
\end{lemma}
\begin{proof}
Skeleton cycles lift through whole paths, and disjoint cycles lift
disjointly. Condition (i) makes the path weights one positive number $L$.
For a directed path $P$, let $P[a,b]$ denote its subpath from $a$
to $b$, including both endpoints. Take any actual arc $u\to z$,
with $u\in P_i,z\in P_j$.
If $i\ne j$, choose $C,K$ from (ii), and let $d\ge1$ be the
forward distance, counted in arcs, from $i$ to $j$ on $C$. Close the prefix
$P_i[s_i,u]$ and suffix $P_j[z,t_j]$ through the forward $C$-route
from $j$ back to $i$. This simple cycle avoids the full lift of $K$
and has weight at most $(|C|-d+1)L\le |C|L=w(K^*)$, where $K^*$
is the full lift of $K$.
NoU forces equality throughout. Positivity gives $d=1$, $u=t_i$
and $z=s_j$, so this is precisely a prescribed endpoint join.

If $i=j$, a backward arc closes a cycle of weight at most $L$,
disjoint from a paired-cycle partner avoiding $i$, of weight at least
$2L$. A forward arc skipping a vertex shortens the lift of a paired
cycle through $i$, still avoiding its partner. Both contradict NoU;
loops are excluded. Only an immediate path-successor arc remains.
All prescribed endpoint joins are present by hypothesis, proving the
asserted neighborhoods. Minimum outdegree two excludes every nonterminal
path vertex. Thus all paths are singletons, giving the conclusion.
\end{proof}

\begin{lemma}[Suppression]\label{red:suppression-cc}
Let $D$ be simple and loopless, with an arc $x\to y$ satisfying
\begin{equation}\label{red:admissible-arc}
 y\not\to x,\qquad N_D^-(x)\cap N_D^-(y)=\varnothing.
\end{equation}
Delete $x$. For every remaining vertex $u$, replace an arc
$u\to x$ by $u\to y$, retaining all other arcs between remaining
vertices. The resulting $D'$ is simple and
loopless and retains each surviving row's outdegree. A factor
containing $x\to y$ suppresses to a factor with the same number
of components. If $D$ has CC, then so does $D'$.
\end{lemma}
\begin{proof}
The two conditions prevent a new loop or a duplicate head. A
factor through $x\to y$ replaces its segment $a\to x\to y$
by $a\to y$. Its cycle has length at least three, so no factor
component disappears.

Write $P$ for the property that every cyclic strong component
induces one directed cycle. This property is preserved by vertex
and arc deletion. It is also preserved by suppressing an
outdegree-one vertex $x\to y$ with $y\not\to x$. Indeed,
every resulting path lifts with the same surviving endpoints,
so different old strong components cannot merge. An old cycle
component containing $x$ shortens to an induced cycle. If $x$
was acyclic, a new arc internal to a surviving component would
give an old closed walk through $x$, a contradiction. Thus no
extra internal arc or cyclic component is introduced.

Fix a cycle $B$ of $D'$. If $y\notin B$, it is an unchanged
cycle of $D$. Its complement is obtained from $D-B$ by deleting
all outgoing arcs of $x$ except $x\to y$ and suppressing $x$;
the preceding closure observations give $P$. If $y\in B$,
its incoming arc has a unique old type. For an unchanged entry,
the complement is $D-(V(B)\cup\{x\})$. For a redirected entry,
insert $x\to y$ to obtain a lifted cycle $B^*$, whose complement
is exactly $D'-B$. CC in $D$, with the deletion observation in
the first case, again gives $P$. This proves CC in $D'$.
\end{proof}

\begin{lemma}[Balanced exits and stationary NoU]
\label{red:stationary-nou}
Let \(G\) have CC, and let \(C,K\) be disjoint
cycles. For every nonnegative balanced circulation \(h\) on its
arcs, the total \(h\)-flow leaving \(C\) equals that leaving \(K\).
If, moreover, \(G\) is strong and every vertex has outdegree three,
then it has a
unique positive probability vector \(\pi\) satisfying
\[
 3\pi(x)=\sum_{y\to x}\pi(y),
 \qquad \sum_x\pi(x)=1.
\]
This vector is a positive NoU weighting. Neither a minimum incoming
degree nor an all-arcs-allowed hypothesis is required for this
conclusion.
\end{lemma}
\begin{proof}
Here a balanced circulation is a nonnegative arc flow whose total
incoming and outgoing flows agree at every vertex; $h(S,T)$ denotes
the total flow on arcs from $S$ to $T$ for disjoint vertex sets.
For a subdigraph, its vertex set is understood in these flow
expressions. Property CC makes \(K\) exactly its strong component
in \(G-C\), and \(C\) exactly its strong component in \(G-K\);
both cycles are induced. In \(G-C\), let \(U\) be the union of the
strict predecessor strong components of \(K\), and put
\(A=U\cup V(K)\). No arc of \(G-C\) enters \(A\) from its
complement, and no arc of \(K\) enters \(U\). Write \(b_h(X)\)
for the total circulation leaving a vertex set \(X\). Cut balance
gives
\[
 b_h(K)\le h(A,V(G)\setminus A)
       =h(V(G)\setminus A,A)
       =h(C,A)\le b_h(C).
\]
Interchange \(C,K\) to obtain equality.

The transition matrix assigning $1/3$ to each outgoing arc is
irreducible and stochastic. The Perron--Frobenius theorem gives
its unique normalized positive stationary vector $\pi$.

Assign flow \(h(u,v)=\pi(u)/3\) to every arc. Stationarity makes
this a positive balanced circulation. Each vertex of an induced
cycle $Z$ has exactly two arcs leaving $V(Z)$, so
\(b_h(Z)=2\pi(Z)/3\). The first part, applied to any disjoint
cycles, yields \(\pi(C)=\pi(K)\), proving NoU.
\end{proof}
\section{Rigidity and splitting of the exceptional graphs}
\label{ex:section}

We verify the two cycle-pair conditions of
Lemma~\ref{red:paired-rigidity} for the graphs in $\mathcal E$.
We also exclude the small configurations that could arise when a
single arc is suppressed to one of the oriented exceptions.

\begin{lemma}\label{ex:rigidity}
Every member of $\mathcal E$ satisfies both hypotheses of
Lemma~\ref{red:paired-rigidity}.
\end{lemma}
\begin{proof}
For the labeled graphs $T_7$ and $X_8$, write $w_i=w(i)$.
For $T_7$, the triangles
\[
 A_i=(i,i+1,i+3),\qquad B_i=(i+2,i+4,i+5)
 \quad(i\in\mathbb Z/7\mathbb Z)
\]
are disjoint directed cycles: their successive differences are
$1,2,4$ and $2,1,4$, respectively. A weighting satisfying their
equal-weight equations has
\[
 E_i=w_i+w_{i+1}-w_{i+2}+w_{i+3}-w_{i+4}-w_{i+5}=0.
\]
The coefficient identity
\[
 7(w_i-w_{i+1})=-2E_i-3E_{i+1}-3E_{i+2}-2E_{i+3}-4E_{i+5}
\]
forces constant weights. The affine maps $z\mapsto az+b$,
$a\in\{1,2,4\}$, preserve the allowed differences and act
transitively on directed arcs. The arc $0\to1$ lies in $A_0$
with disjoint partner $B_0$. As $T_7$ is a tournament, transporting
this pair covers every unordered pair of vertices.

For $J_n$, a transversal choosing one vertex from each pair is
a directed $n$-cycle, and its complementary transversal is disjoint.
Comparing their weights before and after flipping one choice gives
$w(u_i)=w(v_i)$ for each $i$. Comparing the disjoint digons in
different pairs then makes all vertex weights equal. Two vertices
in different pairs belong to a common transversal with its disjoint
partner. Two in one pair form a digon with another pair as a
disjoint digon partner. This includes $n=2$.

For $X_8$, the following seven pairs are directed, disjoint and of
equal lengths; words are read cyclically:
\begin{equation}\label{ex:X8-pairs}
 \begin{array}{c|c}
 016&347\\024&135\\075&236\\127&456\\
 0134&2756\\0235&1647\\0736&1245
 \end{array}
\end{equation}
Put $a=w_0-w_3$, $b=w_1-w_4$, $c=w_2-w_5$, and
$d=w_6-w_7$. The first four equations give
\[
 a+b+d=0,\quad a+c-b=0,\quad a-c-d=0,\quad b+c-d=0.
\]
The middle two give $b=a+c$, $d=a-c$; substitution in the
other two gives $3a=3c=0$. All four differences vanish.
Set $S_0=w_0+w_3$, $S_1=w_1+w_4$, $S_2=w_2+w_5$,
and $S_3=w_6+w_7$. The last three equations are
\[
 S_0+S_1=S_2+S_3,\quad S_0+S_2=S_1+S_3,\quad
 S_0+S_3=S_1+S_2.
\]
They force $S_0=S_1=S_2=S_3$. Together with the vanishing
differences, this makes all eight vertex weights equal.

For pair coverage and later normalization, identify the vertices of
$X_8$ with the nonzero vectors of $\mathbb F_3^2$, where
$\mathbb F_3$ is the field with three elements, by
\begin{equation}\label{ex:X8-vectors}
 \begin{array}{c|rrrrrrrr}
 i&0&1&2&3&4&5&6&7\\\hline
 v_i&(1,0)&(0,1)&(2,1)&(2,0)&(0,2)&(1,2)&(2,2)&(1,1).
 \end{array}
\end{equation}
Its arcs are exactly the pairs with $\det(v_i,v_j)=1$.
Thus the determinant-one linear group
$\operatorname{SL}_2(\mathbb F_3)$ acts by automorphisms
and is transitive on directed arcs: any two determinant-one ordered
bases are related by a determinant-one linear map. It is consequently
vertex-transitive and transitive on the antipodal pairs, which are
precisely the nonadjacent pairs. The adjacent pair $0,1$ lies in
the paired triangle $016$, and the antipodal pair $0,3$ lies in
the paired four-cycle $0134$, by \eqref{ex:X8-pairs}. Transporting
these two witnesses proves the second cycle-pair condition.
\end{proof}

\begin{lemma}[Splitting an oriented exception]\label{ex:split}
Let $D$ be simple, loopless and digon-free, with CC,
$\delta^+(D)\ge3$ and $\delta^-(D)\ge2$. Suppose $x\to y$
satisfies $N_D^-(x)\cap N_D^-(y)=\varnothing$. Suppressing this
arc cannot give $T_7$ or $X_8$.
\end{lemma}
\begin{proof}
Suppose otherwise. Every predecessor of $x$ survives, since
$y\not\to x$. The merged column has indegree three. Its two
disjoint original incoming row sets therefore have sizes
\[
 a=d_D^-(x),\qquad b=d_D^-(y)-1,\qquad
 a+b=3,\quad a\ge2,\quad b\ge1.
\]
Hence $a=2,b=1$. Let $z$ be the unique surviving original
predecessor of $y$. Arc transitivity of either exception lets us
normalize $z\to y$ as specified below; the other two merged
incoming arcs originally entered $x$.

If the suppressed graph is $T_7$, normalize $y=0,z=6$.
Then $3,5\to x$, $6\to0$, $x\to0$ and $0\to1,2,4$
are original arcs, and all Paley arcs among $1,\ldots,6$ are
unchanged. Digon-freeness excludes heads $3,5$ of $x$.
Its at least three heads include $0$; the only other candidates
are $1,2,4,6$. Thus it has an arc to some $j\in\{1,2,4\}$.
Each row of the following table lists original cycles:
\begin{equation}\label{ex:split-T7}
 \begin{array}{c|c|c|c}
 j&H&C&K\\\hline
 1&(4,6,0)&(x,1,3)&(x,1,2,3)\\
 2&(4,6,0)&(x,2,3)&(x,2,3,5)\\
 4&(2,6,0)&(x,4,5)&(x,4,1,5)
 \end{array}
\end{equation}

If the suppressed graph is $X_8$, normalize $y=0,z=4$, using
\eqref{ex:X8-vectors}, and name the removed vertex $8$.
The original rows on $0,\ldots,7$ are the $X_8$ rows with
$5\to0,6\to0$ replaced by $5\to8,6\to8$; the arc
$4\to0$ is unchanged and $8\to0$ is present. Choose another
head $h$ of $8$. Digons exclude $5,6$ and loops exclude $8$,
so $h\in\{1,2,3,4,7\}$. Reading words cyclically gives:
\begin{equation}\label{ex:split-X8}
 \begin{array}{c|c|c|c}
 h&H&C&K\\\hline
 1&168&024&347\\
 2&0164&2758&2358\\
 3&024&358&368\\
 4&127&458&4568\\
 7&587&024&236
 \end{array}
\end{equation}

In every row of both tables, $H$ is disjoint from $C,K$, while
$C,K$ intersect and have different arc sets. All listed arcs
are unchanged skeleton arcs, specified incoming arcs of $x$, or
the chosen extra head of $x$. The union of $C,K$ is therefore
contained in one cyclic strong component of $D-H$ which cannot
induce a single directed cycle. This contradicts CC in every case.
\end{proof}
\section{The cycle-factor case}
\label{class:section}

\subsection{The regular input}

\begin{lemma}\label{reg:ordinary}
In a strong three-diregular digraph with a positive NoU weighting,
every two vertex-disjoint cycles have equal ordinary lengths.
\end{lemma}
\begin{proof}
The bipartite incidence graph has vertex classes
$\{u^+:u\in V(D)\}$ and $\{v^-:v\in V(D)\}$, with an edge
$u^+v^-$ for each arc $u\to v$. It is three-regular, so repeated
application of Hall's theorem partitions its edges into three
perfect matchings. Hence every arc is factor-allowed. Theorem~\ref{comp:cc}
gives CC. Assign unit flow to every arc; three-diregularity makes
this a balanced circulation. For any two disjoint cycles $C,K$,
CC makes both cycles induced, so their exit flows are $2|C|$ and
$2|K|$. The balanced-exit conclusion of
Lemma~\ref{red:stationary-nou} makes these flows equal. Thus
$|C|=|K|$, as required.
\end{proof}

\begin{lemma}\label{class:regular}
A strong three-diregular digraph admitting a positive NoU weighting
belongs to $\mathcal E$, and that weighting is constant.
\end{lemma}
\begin{proof}
Lemma~\ref{reg:ordinary} supplies ordinary NoU and its proof gives CC.
If there is a
digon, Theorem~\ref{comp:digon} gives $J_n$. If the girth is
three, Tan's classification gives $T_7$ or $X_8$
\cite[Theorem~3]{Tan2017}. Girth four is impossible by
\cite{Tan2020}.

At girth at least five, suppose all cycle factors are Hamiltonian.
The companion classification \cite[Theorem~1.1]{HieuHamilton2026}
states that a finite simple three-diregular digraph with this
property and ordinary NoU is isomorphic to $T_7$. Its hypotheses
now hold, so this contradicts the girth bound. Otherwise
take a factor with at least two components. Exactly two components
are excluded by \cite[Theorem~1.1]{Do2026TwoFactor}; at least
three are excluded by \cite{HeChengGao2022}, whose exceptional
family contains digons.

Thus $D\in\mathcal E$. The disjoint equal-length cycle pairs
used in Lemma~\ref{ex:rigidity} force all its original vertex
weights to be equal.
\end{proof}

\subsection{The minimum-order reduction}

Let $\mathcal A$ consist of strong simple loopless digraphs with
exact outdegree three, minimum indegree two, a positive
NoU weighting, and every arc factor-allowed. Every member has a
cycle factor and has CC by Theorem~\ref{comp:cc}. Minimum order
below is taken over the whole class, with its positive weighting
allowed to vary.

\begin{lemma}\label{class:prepared}
Every member of $\mathcal A$ belongs to $\mathcal E$.
\end{lemma}
\begin{proof}
Choose a minimum-order counterexample $D\in\mathcal A$ and fix
a positive NoU weighting of $D$. It is digon-free by
Theorem~\ref{comp:digon}. It is not three-diregular by
Lemma~\ref{class:regular}, so the average indegree three and the
lower bound two give a vertex $v$ with $N_D^-(v)=\{s,t\}$.
Name its predecessors so that $t\not\to s$, possible by
digon-freeness. Then $v\not\to s$ and
$N_D^-(s)\cap N_D^-(v)=\varnothing$.

Choose a factor containing the allowed arc $s\to v$ and suppress
that arc by Lemma~\ref{red:suppression-cc}. Its selected cycle has
length at least three, so the factor survives in $D'$. The graph
$D'$ has CC and exact outdegree three, and is strong by
Lemma~\ref{comp:factor-strong}. Give it the new positive stationary
NoU weights from Lemma~\ref{red:stationary-nou}. Maximum-packing
preparation (Lemma~\ref{red:prepared-reduction}) produces a member
$K\in\mathcal A$ of order at most $|V(D)|-1$. Minimality gives
$K\in\mathcal E$. Its paths cover all of $D'$, so
Lemmas~\ref{red:paired-rigidity} and~\ref{ex:rigidity} give
$D'=K$.

If $D'=J_n$, one of its $n\ge2$ digons avoids the merged vertex
$v$ and remains unchanged in $D$, a contradiction. If $D'$ is
$T_7$ or $X_8$, Lemma~\ref{ex:split} excludes precisely this
suppression: $D$ has CC, is digon-free, and both suppressed
endpoints have indegree at least two. All possibilities contradict
the choice of $D$.
\end{proof}

\subsection{The factor classification}

\begin{theorem}[Cycle-factor case]\label{thm:factor-case}
Let $D$ have minimum outdegree at least three and a cycle factor,
and let $w$ be a positive vertex weighting. Then $(D,w)$ has NoU
if and only if $D\in\mathcal E$ and $w$ is constant.
\end{theorem}

\begin{proof}[Proof of Theorem~\ref{thm:factor-case}]
Fix the given cycle factor. Retain its outgoing arc and two other
outgoing arcs in each row, obtaining a spanning subdigraph $D_0$
with outdegree three at every vertex and the original positive NoU weights.
Lemma~\ref{red:prepared-reduction} gives an endpoint core in
$\mathcal A$, which belongs to $\mathcal E$ by
Lemma~\ref{class:prepared}. Its lifting paths partition \emph{all}
original vertices, and its required endpoint joins are actual arcs
of $D_0\subseteq D$. Apply Lemma~\ref{red:paired-rigidity} in
the full original $D$, using Lemma~\ref{ex:rigidity}. All paths
are singletons, $D$ is exactly that exceptional digraph, and its
original vertex weights are constant.

Conversely, $T_7$ has the step-one Hamilton cycle, $X_8$ has the
factor with two components $0134+2756$, and two complementary transversals
form a factor of $J_n$. The ordinary NoU properties of $T_7,X_8$
are supplied by \cite[Theorem~3]{Tan2017}.
The digraph $J_2$ is the bidirected complete graph on four vertices,
so every disjoint cycle pair consists of two digons. For $n\ge3$,
every digon of $J_n$ is one of its designated pair digons, and every
non-digon cycle visits
all pairs. Two disjoint such cycles must each use one vertex of
every pair and both have length $n$; a cycle disjoint from a pair
digon must be another pair digon. Thus $J_n$ also has ordinary
NoU. Constant positive weights preserve these equalities.
\end{proof}

\section{Exceptional packing cores and return signatures}\label{sec:packing}

\begin{proposition}\label{thm:structure}
Suppose $(D,w)$ has positive NoU and $\delta^+(D)\ge3$. For every
cycle packing $F$ covering as many vertices as possible, let
$B=V(F)$, $U=V(D)\setminus B$ and $R=R_F$. Then $R$ has a unique
terminal strong component $T\subseteq B$. Its prepared endpoint
graph is a member $H\in\mathcal E$, its paths have a common positive
weight $L$, and the only arcs inside $B$ are consecutive path arcs
and the prescribed exceptional endpoint joins. No endpoint has a
head outside $B$. Moreover,
\[
 E(R[B])\subseteq T\times T,\qquad R-T\text{ is acyclic}.
\]
\end{proposition}
\begin{proof}
Apply Lemma~\ref{red:prepared-reduction} to a terminal component $T$.
Its endpoint graph has a genuine cycle factor, so
Theorem~\ref{thm:factor-case} gives $H\in\mathcal E$ and equal path
weights. Apply Lemma~\ref{red:paired-rigidity} to $D[B]$, using
Lemma~\ref{ex:rigidity}. Its arc conclusion needs no internal
minimum-outdegree bound on $D[B]$. The within-path arcs belong to
$F$ and disappear in $R$. Each remaining join has the form
$t\to\alpha_s=f(s^-)$ and becomes $t\to s^-$, with both ends in $T$.
Thus $E(R[B])\subseteq T\times T$. A cycle in $R-T$ cannot meet $U$
by maximum-packing preparation and cannot lie in $B\setminus T$ by
this arc description. Hence $R-T$ is acyclic. Another terminal
component would have internal minimum outdegree at least two and
would give a cycle outside $T$, proving uniqueness.
\end{proof}

By the converse of Theorem~\ref{thm:factor-case}, every core
$H\in\mathcal E$ has ordinary NoU. We record three further properties.

For distinct $i,j\in V(H)$, define the return-signature set
\[
 \Sigma_H(i,j)=\{\,|K|-\ell(Q):
 Q\text{ is a simple $j$-to-$i$ path},\ K\text{ is a cycle},
 V(Q)\cap V(K)=\varnothing\,\},
\]
where $\ell(Q)$ counts arcs. Vertex words below are read linearly for
paths and cyclically for cycles.

\begin{lemma}\label{lem:core}
Every $H\in\mathcal E$ has the following properties.
\begin{enumerate}[label=(\roman*)]
\item Distinct vertices have distinct open outneighborhoods.
\item If $i\to j$ is an arc, then $\Sigma_H(i,j)=\{1\}$.
If it is not an arc, $\Sigma_H(i,j)$ contains two different values.
\item For every arc $i\to j$, there are cycles $C,K$ with
$V(C)\cap V(K)=\{j\}$, $i\to j\in E(C)$ and $|C|\ne|K|$.
\end{enumerate}
\end{lemma}
\begin{proof}
Adjacent vertices have different open outneighborhoods, because
one of the neighborhoods contains the other vertex. This proves (i)
for $T_7$. In $J_n$ the layer supports distinguish nonadjacent
vertices. For $X_8$, use the determinant model
\eqref{ex:X8-vectors}: its arcs satisfy $\det(v_i,v_j)=1$.
Nonadjacent pairs are antipodal and have disjoint nonempty
outneighborhoods, proving (i).
The group $\operatorname{SL}_2(\mathbb F_3)$ is transitive on
arcs, on reversed arcs, and on ordered antipodal pairs.

If $i\to j$, closing any return path $Q$ with that arc gives a
cycle disjoint from its partner $K$. Ordinary NoU in $H$ therefore
gives $|K|=\ell(Q)+1$. The set of such witnesses is nonempty:
Lemma~\ref{ex:rigidity} supplies a paired cycle containing $i,j$;
such a cycle is induced, since a chord would close a shorter cycle
still disjoint from its partner. Thus it uses the arc $i\to j$.
Deleting that arc gives a return path of signature one.

For nonarcs in $T_7$, affine automorphisms reduce to $(i,j)=(0,3)$.
In $X_8$, the determinant model reduces to $(0,3)$, an antipodal
pair, and $(0,4)$, a reversed arc. The following two witnesses
in each row have different signatures. The columns $Q,K$ give
a return path and its disjoint cycle.
\[
\begin{array}{c|cc|cc|cc|cc}
 H&i&j&Q&K&|K|-\ell(Q)&Q'&K'&|K'|-\ell(Q')\\\hline
 T_7&0&3&3450&126&0&350&124&1\\
 X_8&0&3&3450&127&0&34560&127&-1\\
 X_8&0&4&4560&127&0&450&127&1
\end{array}
\]
For $J_n$, place $i$ in layer zero and let $j$ lie at cyclic
layer distance $d\ge2$. A transversal path from $j$ through
layers $d,d+1,\ldots,n-1,0$ ends at $i$ and avoids the digon in
layer one. Inserting the mate of $j$ just after $j$ gives a second
return path with the same partner. Their signatures are
$2-n+d$ and $1-n+d$. The graph $J_2$ has no nonarcs.

For (iii), arc transitivity reduces $T_7$ to $0\to1$, with
$C=0123$, $K=156$, and $X_8$ to $0\to1$, with
$C=0134$, $K=127$. These have lengths four and three and meet
only at the target vertex. In $J_n$, $n\ge3$, a mate arc uses its
digon for $C$ and a transversal through the target for $K$.
A forward-layer arc uses a transversal for $C$ and the target's
layer digon for $K$. The lengths are two and $n$. Finally,
$J_2$ is the bidirected complete graph on four vertices: if
$a,b$ are the vertices other than $i,j$, take $C=ija$, $K=jb$.
\end{proof}

\section{Detours and attachment classes}\label{sec:detours}

Use the packing structure of Proposition~\ref{thm:structure}. Write
$P_i$ for the paths of the exceptional core $H$, $s_i,t_i$ for
their ends, and $L$ for their common weight. We assume here that
$D$ is strong. For $y\in P_i$, put
\[
 a_i(y)=w(\text{vertices of $P_i$ strictly before $y$}),\qquad
 b_i(y)=a_i(y)+w(y).
\]
Thus $0\le a_i(y)<L$ and $0<b_i(y)\le L$.
A \emph{detour} is a sequence $x,u_1,\ldots,u_r,y$, with $r\ge1$,
all $u_k\in U$, $x,y\in B$, and all vertices distinct except
possibly $x=y$. Consecutive vertices are joined by arcs.

\begin{lemma}\label{lem:detours}
A detour from $x\in P_i$ to $y\in P_j$, with interior weight $q$,
has exactly one of the following forms:
\begin{enumerate}[label=(\roman*)]
\item $i=j$, $x$ strictly precedes $y$, and $q=a_i(y)-b_i(x)$;
\item $i\ne j$, $i\to j\in E(H)$, and $q=L-b_i(x)+a_j(y)$.
\end{enumerate}
\end{lemma}
\begin{proof}
If $i=j$ and $y$ does not strictly follow $x$, the detour closes
along $P_i$ to a cycle contained in $P_i\cup U$. The graph $H-i$
has minimum outdegree at least two and hence two unequal nested
cycles. Their full lifts avoid that detour cycle, contradicting
NoU. This includes the case $x=y$. A strictly forward detour can
replace its interval in a paired lifted core cycle through $i$;
the unchanged partner forces $b_i(x)+q=a_i(y)$.

Suppose $i\ne j$. For any return path $Q$ and disjoint partner $K$
in the definition of $\Sigma_H(i,j)$, close the detour by the
suffix of $P_j$, the full intermediate $Q$-paths, and the prefix
of $P_i$. The resulting simple cycle is disjoint from the full
lift of $K$. Its weight gives
\[
 b_i(x)+q-a_j(y)=(|K|-\ell(Q))L.
\]
The left side is fixed. Lemma~\ref{lem:core}(ii) excludes a nonarc
and makes the right side $L$ for an arc. This proves (ii).
\end{proof}

In particular, replacing an arc of any core cycle by a detour of
type (ii), using the appropriate prefix and suffix, preserves
that cycle's total lifted weight.

\begin{lemma}\label{lem:owners}
Every $u\in U$ is reachable from exactly one path $P_i$ by a
route whose vertices after its first vertex lie in $U$.
The corresponding sets $U_i$ partition $U$. An arc from $P_i$
to $U$ enters $U_i$, and every arc between vertices of $U$
stays in one set $U_i$.
Every sink of $D[U]$ in $U_i$ has exactly one head on each
path $P_j$ with $j\in N_H^+(i)$, and no other heads.
\end{lemma}
\begin{proof}
Strongness gives a route from $B$ to $u$; take its last $B$-vertex.
This proves existence of an index, called an ingress label.
First take a sink $z$ of $D[U]$ with ingress label $i$, and fix
one ingress route from $x\in P_i$. Set $h=b_i(x)$ plus the weight
of its vertices after $x$, including $z$. Every head $y$ of $z$
is in $B$. Lemma~\ref{lem:detours} gives
\[
 h=a_i(y)\quad\text{if }y\in P_i,\qquad
 h=L+a_k(y)\quad\text{if }y\in P_k,
 \ i\to k\in E(H),
\]
and forbids all other path labels. Strict increase of each $a_k$
allows at most one head on each path. An own-path head would force
$h<L$, whereas any other head forces $h\ge L$. Since $z$ has at
least three heads, it has no own-path head and has exactly one
head on each of the three paths labeled by $N_H^+(i)$.

If $z$ had ingress labels $i,j$, these head labels would give
$N_H^+(i)=N_H^+(j)$. Lemma~\ref{lem:core}(i) implies $i=j$.
For arbitrary $u\in U$, follow a $U$-only path to a sink $z$.
An ingress path and this continuation cannot intersect before
$u$, since that would give a cycle in $D[U]$. Thus every ingress
label of $u$ is a label of $z$, proving uniqueness. Extending
an ingress route by any $U$-arc proves the last assertions.
\end{proof}

\begin{lemma}\label{lem:root-exits}
A detour from $P_i$ to $P_j$, $i\ne j$, ends at $s_j$.
\end{lemma}
\begin{proof}
Suppose instead that it goes from $x\in P_i$ to $y\ne s_j$ in
$P_j$. By Lemma~\ref{lem:detours}, $i\to j$ is a core arc.
Choose $C,K$ from Lemma~\ref{lem:core}(iii). Replace the arc
$i\to j$ of $C$ by the detour. This gives a cycle $C'$ of weight
$|C|L$ using the prefix of $P_i$ through $x$, the detour in $U_i$,
and the suffix of $P_j$ starting at $y$.

Let $x_j$ immediately precede $y$ on $P_j$. It is nonterminal,
so its only $B$-head is $y$, and it has at least two $U$-heads.
Follow one of them through $U_j$ to a sink $z$ of $D[U]$.
Lemma~\ref{lem:owners} says that $z$ has a head $y_k$ in every
path $P_k$ with $j\to k\in E(H)$. Choose the one for the arc
$j\to k$ used by $K$. Replace that arc by the detour from $x_j$
through $U_j$ to $y_k$, obtaining a cycle $K'$ of weight $|K|L$.

These cycles are disjoint. Their core paths meet only in $P_j$,
where $C'$ uses the suffix from $y$ and $K'$ the prefix through
its immediate predecessor. Their uncovered vertices lie in the
disjoint sets $U_i,U_j$. NoU now contradicts $|C|\ne|K|$.
\end{proof}

\section{The replacement classification}\label{sec:classification}

\begin{proof}[Proof of Theorem~\ref{thm:main}]
For necessity, choose a maximum cycle packing and use the paths and
attachment classes above. Put $A_i=D[V(P_i)\cup U_i]$.
Their vertex sets partition $V(D)$. By the packing structure and
Lemmas~\ref{lem:detours}--\ref{lem:root-exits}, every arc between
different replacements has the form
\[
 v\in V(A_i)\ \longrightarrow\ s_j,\qquad i\to j\in E(H).
\]
Each $A_i$ is acyclic: a cycle there would avoid
the two unequal nested-cycle lifts in $H-i$, contradicting NoU.
Every vertex of $A_i$ is reachable from $s_i$ inside $A_i$, by
prefixing its ingress route with the appropriate part of $P_i$.
Consequently $s_i$ is its unique source.

We verify the equal-path condition and the exact exit rows.
Set $h_i(v)=b_i(v)$ on $P_i$. For $u\in U_i$, use an ingress
route from $x\in P_i$ and put $h_i(u)=b_i(x)$ plus its weight
after $x$, through $u$. To see that this is well-defined, fix a
$U$-only continuation from $u$ to a sink $z$. Its $B$-heads
are starts of neighboring paths, by Lemma~\ref{lem:root-exits}.
Lemma~\ref{lem:detours} therefore gives
\[
 h_i(u)+w(\text{continuation strictly after $u$, through $z$})=L.
\]
Every ingress route concatenates simply with this continuation,
since $D[U]$ is acyclic. This proves independence of the ingress
route and the bound $h_i(u)\le L$.

For each internal arc $v\to q$ of $A_i$,
\begin{equation}\label{eq:heights}
 h_i(q)=h_i(v)+w(q).
\end{equation}
For arcs within $P_i$ this is immediate, and for arcs into or
inside $U_i$ it follows by extending an ingress route. For an
arc $u\to q$ from $U_i$ back to $P_i$, the same-path detour
identity gives $h_i(u)=a_i(q)$, which again proves
\eqref{eq:heights}.

Every vertex with an external head has height $L$: this is true
for the endpoints $t_i$, and for $U_i$ it follows from the
cross-path identity with target $s_j$. Such a vertex cannot have
an internal head, by \eqref{eq:heights}, positivity and the bound
$h_i\le L$. Conversely an internal sink must have external heads,
and its only possible heads are the three $s_j$ with
$j\in N_H^+(i)$. Minimum outdegree three forces all three.
Every nonsink therefore has only internal heads and has at least
three of them. Finally, telescoping \eqref{eq:heights} along any
entry-to-sink path gives its total weight $L$. This proves the
balanced acyclic replacement description.

Conversely, construct $D$ by balanced acyclic replacements of
$H\in\mathcal E$. It is strong: from any vertex reach a sink,
follow core arcs to any desired entry, then reach the desired
vertex inside that replacement. The degree requirements give
$\delta^+(D)\ge3$. A cycle must enter every replacement it
visits at its unique entry and cannot visit it twice. It thus
projects to a simple core cycle, with weight multiplied by $L$.
Disjoint cycles project disjointly, because two visits to the
same replacement would share its entry. Ordinary NoU in $H$
therefore gives positive NoU in $D$.
\end{proof}

\begin{proof}[Proof of Corollary~\ref{cor:ordinary}]
Apply Theorem~\ref{thm:main} with unit weights. The common path
weight is an integer $m\ge1$. In an acyclic replacement, any
two entry-to-$v$ paths have equal weight: append the same fixed
$v$-to-sink suffix, which concatenates simply by acyclicity.
Their common number of vertices defines the level of $v$.
Every internal arc increases the level by one; every sink has
level $m$, and only the entry has level one. This gives exactly
the stated construction. Its converse follows from the weighted
theorem, since every entry-to-sink path has $m$ vertices.
\end{proof}

\begin{samepage}
\section{Consequences and the non-strong case}\label{sec:consequences}

We first record the consequences of Theorem~\ref{thm:factor-case}
for Tan's conjecture \cite{Tan2020} and the bipartite conjecture
of Henning and Yeo \cite{HenningYeo2012}.

\begin{corollary}[Tan's conjecture]\label{cor:tan}
A three-diregular digraph contains two vertex-disjoint cycles of
different lengths if and only if it does not belong to $\mathcal E$.
\end{corollary}
\end{samepage}
\begin{proof}
Hall's theorem applied to the three-regular bipartite incidence
graph supplies a cycle factor. Apply Theorem~\ref{thm:factor-case}
with unit vertex weights.
\end{proof}

\begin{corollary}[Henning--Yeo conjecture and extension]\label{cor:henning-yeo}
Let $D$ be bipartite with $\delta^+(D)\ge3$ and a cycle factor.
For every positive vertex weighting, $D$ contains two vertex-disjoint
cycles of different weights. In particular, every bipartite
three-diregular digraph contains two vertex-disjoint cycles of
different lengths.
\end{corollary}
\begin{proof}
Otherwise Theorem~\ref{thm:factor-case} gives $D\in\mathcal E$.
None of these cores is bipartite: $T_7$ and $X_8$ contain directed
triangles, while $\{u_0,v_0,u_1\}$ induces a triangle in the
underlying undirected graph of every $J_n$, $n\ge2$.
The final assertion follows from Hall's theorem and unit weights.
\end{proof}

\begin{corollary}\label{cor:girth}
Every strong ordinary-NoU digraph of minimum outdegree at least
three has girth $2m$ or $3m$ for some integer $m\ge1$.
In particular, every strong digraph of minimum outdegree at least
three whose girth is relatively prime to six has two vertex-disjoint
cycles of different lengths.
\end{corollary}
\begin{proof}
Every cycle in the layered replacement has length $m$ times
that of its projected core cycle, and every core cycle lifts.
The girths of $J_n,T_7,X_8$ are two, three and three.
\end{proof}

\begin{corollary}\label{cor:factor}
A strong positive-NoU digraph of minimum outdegree at least
three has a cycle factor if and only if every replacement in
Theorem~\ref{thm:main} is a singleton. If it is not one of the
exceptional cores with constant weights, it has at least three
indegree-one vertices with the same predecessor. In particular,
minimum indegree two forces exactly the exceptional cores.
\end{corollary}
\begin{proof}
Consider a nontrivial replacement with entry $s$. Let $h(v)$ be
the common total vertex weight of an $s$-to-$v$ path inside it.
This is well-defined: appending the same $v$-to-sink suffix to
two such paths gives simple entry-to-sink paths, whose weights
agree by balance. Every internal arc $u\to v$ therefore satisfies
$h(v)=h(u)+w(v)$, and $h(s)=w(s)$.
For a head $v$ of $s$, this gives $h(v)-w(v)=w(s)$. Any other
internal predecessor $u$ would have $h(u)=w(s)$, impossible:
reachability and positivity give $h(u)>w(s)$ for $u\ne s$.
No external arc enters $v$, so every head of $s$ has $s$ as its
sole predecessor. There are at least three such heads. Their
required factor arcs cannot all leave $s$, excluding a cycle
factor. If every replacement is a singleton, the graph is a
core, its weights are constant, and it has a factor.
\end{proof}

\begin{samepage}
\begin{corollary}\label{cor:minimum-order}
Among strong digraphs of minimum outdegree at least three
without a cycle factor, the minimum order admitting positive
NoU is seven, and the minimum order admitting ordinary NoU is
sixteen. In each case the underlying minimum-order graph is
unique up to isomorphism.
\end{corollary}
\end{samepage}
\begin{proof}
Every core has at least four vertices. A nontrivial replacement
contains its entry and at least three heads, so adds at least
three vertices. This gives the weighted lower bound seven.
Equality forces the core $J_2$ and one entry with three sink
children replacing a single core vertex. Give that entry weight
$a$, its children weight $L-a$, and the other three vertices
weight $L$, where $0<a<L$. This attains the bound and describes
all equality cases.

For unit weights a proper replacement has common height
$m\ge2$. Each level after the first has at least three vertices,
so every replacement contains at least $3m-2$ vertices. Thus
\[
 |V(D)|\ge |V(H)|(3m-2)\ge12m-8\ge16.
\]
Equality forces $H=J_2$, $m=2$, and three sinks at each of its
four entries. This is precisely $BT(3,3,3,3)$ from
\cite{Tan2021}. The construction proves attainability and
uniqueness.
\end{proof}

\begin{proposition}\label{prop:prefix}
Every positive-NoU digraph with minimum outdegree at least
three has a unique terminal strong component $S$ containing
all its cycles. Its complement is acyclic. Consequently the
full class is obtained by adding an acyclic prefix to the
strong replacements of Theorem~\ref{thm:main}, with no arcs
from the terminal component to the prefix and with every prefix vertex still
having at least three total outneighbors. Prefix weights are
arbitrary positive numbers.
\end{proposition}
\begin{proof}
A terminal component retains minimum outdegree at least three,
so it contains two unequal-weight nested cycles. A cycle in
another component would be disjoint from both, contradicting
NoU. A second terminal component would also contain a cycle,
so the terminal component is unique. All other components are
acyclic singletons. The converse holds because adding such a
prefix creates no new cycles. The ordinary decomposition is
also given in \cite[Theorem~4]{Tan2023}.
\end{proof}

Thus the girth conclusion of Corollary~\ref{cor:girth} also
holds without a strong-connectivity assumption: all cycles
belong to the terminal component. In particular, every finite
simple digraph with minimum outdegree at least three and
\emph{girth exactly five} has two disjoint cycles of different
lengths. A lower bound of five on the girth alone is insufficient:
the four-root layered replacements have arbitrarily large
even girth and ordinary NoU.

\section*{Declarations}
\paragraph{Funding.} This research received no external funding.
\paragraph{Competing interests.} The author declares no competing interests.
\paragraph{Data availability.} This theoretical study uses no external
dataset.

\end{document}